\documentclass[11pt]{amsart}

\usepackage{amsmath,amssymb,amsthm,graphicx,stmaryrd}
\usepackage{verbatim,enumitem,xcolor}
\usepackage{mathtools,cancel}
\usepackage{nicefrac}

\usepackage[displaymath, mathlines]{lineno}

\usepackage[a4paper, margin=2.5cm]{geometry}

\usepackage{hyperref}

\numberwithin{equation}{section}

\newcommand{\sss}{\scriptscriptstyle}
\newcommand{\bb}[1]{\mathbb{#1}}

\newcommand{\dd}{\mathrm d}

\newcommand{\PP}{\bb{P}}
\newcommand{\EE}{\bb{E}}

\newcommand{\eps}{\varepsilon}

\renewcommand{\max}{\mathrm{max}}

\newcommand{\e}[1]{\mathrm{e}^{#1}}

\newcommand{\oo}{\infty}

\newcommand{\es}{\varnothing}
\newcommand{\se}{\subseteq}

\newcommand{\one}{\hbox{\rm 1\kern-.27em I}}

\newcommand{\be}{\begin{equation}}
\newcommand{\ee}{\end{equation}}

\def\ba#1\ea{\begin{linenomath}\begin{align*}#1\end{align*}\end{linenomath}}
\def\ban#1\ean{\begin{linenomath}\begin{align}#1\end{align}\end{linenomath}}

\newtheoremstyle{slthm}
     {}
     {\baselineskip}
     {\slshape}
     {\parindent}
     {\scshape}
     {.}
     { }
     {}

\theoremstyle{slthm}
\newtheorem{definition}{Definition}[section]
\newtheorem{theorem}[definition]{Theorem}
\newtheorem{proposition}[definition]{Proposition}
\newtheorem{lemma}[definition]{Lemma}

\title{One-table theorem for a Chinese 
restaurant processes with group arrivals}

\author{J. E. Bj\"ornberg, C. Mailler}
\date{\today}

\begin{document}

\begin{abstract}
We introduce a variant of the Chinese restaurant process in which
customers enter the restaurant in groups of i.i.d.\ sizes, instead of
arriving one by one.
We pay particular attention to the case when the group-size has
infinite mean but satisfies a ``non-explosion'' condition;
then we show that, almost surely as time goes to infinity, almost all
customers sit at the same table, and the index of this table
converges to a finite random variable. 
We also prove convergence theorems for the two other, easier cases:
(1) when the group-sizes have finite mean, the vector of proportions
of customers sitting at each table converges to some stick-breaking
partition of the unit interval, and (2) when the group-sizes have
heavy tails (i.e.\ when the non-explosion condition fails), almost all
customers sit at the same table, and only finitely many tables are
ever occupied. 
\end{abstract}

\maketitle

\section{Model and main results}
In the Chinese restaurant process (CRP) of Aldous~\cite{Aldous} and Pitman~\cite{Pitman} (introduced earlier by Hoppe~\cite{Hoppe} under a different name), customers arrive sequentially in a restaurant and, when they arrive, they either sit at an already opened table with probability proportional to the number of customers already sat at this table, or open a new table with probability proportional to a parameter~$\theta>0$.
For all $n\geq 0$ and $i\geq 1$, we let $X_i(n)$ be the size of the $i$-th table at time~$n$ (i.e.\ when~$n$ customers have entered the restaurant); $X_i(n)= 0$ if the table has not been opened yet. 
By definition, for all $n\geq 0$, $(X_i(n))_{i\geq 1}$ is a partition of $\{1, \ldots, n\}$.
One of the main results on the CRP is that $(X_i(n)/n)_{i\geq 1}$ (seen as a partition of $[0,1]$) converges in distribution to GEM$(1,\theta)$ (a distribution named after Griffiths, Engen, and McCloskey).
The CRP has many applications, in particular to Bayesian statistics and population genetics.
Since its introduction, it has been generalised in several ways: a two-parameter version (see Pitman~\cite{Pitman}), a CRP with Indian buffet (see Griffiths and Ghahramani~\cite{IndianBuffet}), a CRP with cocktail bar (see M{\"o}hle~\cite{Mohle}), an inhomogeneous CRP in which tables have different weights (see Bj\"ornberg, Mailler, M\"orters and Ueltschi~\cite{BMMU}), etc.

In this paper, we consider a generalisation of the CRP in which customers arrive in groups instead of arriving one by one. We assume that the sizes of the groups are independent and identically-distributed and that all the customers in a group sit at the same table chosen at random as follows:
the group sits at an already occupied table with probability proportional to the number of customers already sat at this table, or open a new table with probability proportional to a parameter~$\theta>0$. 

As in the original CRP, we are interested in the sizes of the tables in the restaurant at large times and we use the same notation $X_i(n)$ for the size of the $i$-th table at time $n$, for all $n\geq 0$ and $i\geq 1$. 
We also let $M_n$ be the number of tables that have been opened before or at time~$n$.
Unsurprisingly, the asymptotic behaviour of the table-sizes depends on
the group-size distribution~$\mu$. 
For all $i\geq 1$, we let $W_i$ be the size of the $i$-th group; by definition, $(W_i)_{i\geq 1}$ is a sequence of i.i.d.\ random variables of distriubution~$\mu$.
We let $W$ be a copy of $W_1$ and $h(s) = \mathbb E[s^{W +1}]$.
In the following, we assume that $W\geq 1$ almost surely, i.e.\ that the groups of customers cannot be empty.

\subsection{The ``heavy-tailed'' case}
The most interesting case is when the group-sizes are ``heavy-tailed'' 
in the sense that
\begin{equation*}
  \refstepcounter{equation}\tag{inf-mean}\label{eq:inf-mean} 
\EE[W]=+\infty,
\end{equation*}
but satisfy the ``non-explosion'' condition 
\begin{equation*}
 \refstepcounter{equation}\tag{no-expl}\label{eq:no-expl}
\int_{1-\varepsilon}^1 \frac{\mathrm ds}{h(s)-s} = -\infty\quad\quad (\forall \eps\in(0,1)).
\end{equation*}
In this case, we prove the following:
\begin{theorem}
\label{thm:one-table-discr}
If the group-size distribution satisfies~\eqref{eq:inf-mean} and~\eqref{eq:no-expl}, then
$M_n\to\infty$ almost surely as $n\uparrow\infty$ and
there exists a random index $i_\ast$ such that
\be\label{eq:one-table}
\frac{X_{i_\ast}(n)}{\sum_{i=1}^n W_i} \to 1,
\ee
in probability as $n\to\oo$.
If, in addition, the function $g(x):=(1-h(1-x))/x$ satisfies
\be\label{eq:g-big}
\frac{g(x)}{\log\log(\frac1x)}\to \oo \qquad
\text{as }x\to0,
\ee
then the convergence \eqref{eq:one-table} holds almost surely.
\end{theorem}


{\bf Discussion of the assumptions of Theorem~\ref{thm:one-table-discr}:}
First note that the condition \eqref{eq:g-big} implies~\eqref{eq:inf-mean}, since $g(x)\to h'(1-)$ as $x\to0$ and since $h'(1-) = \mathbb EW$. 
Also note that, as one will see in the proof,
\eqref{eq:g-big} can be replaced by the following weaker assumption:
\be\label{eq:g-big2}
g(x)\gg \log\Big(
\int_x^{x_0} \frac{\dd u}{u (g(u)-1)}
\Big),
\qquad\text{as }x\to 0.
\ee
We do not know whether \eqref{eq:g-big2} is necessary for the
convergence in  \eqref{eq:one-table} to hold almost surely.
A concrete example of group-size distribution
that satisfies~\eqref{eq:no-expl} and~\eqref{eq:g-big} (and
thus~\eqref{eq:inf-mean}) is the distribution whose probability
generating function 
$h(s) = \mathbb E[s^{W+1}]$ satisfies
\be\label{eq:h-special}
h(s)=s+(1-s)\log(1-s),\qquad
\text{for all }s\in [0,1).
\ee
Other examples of group-size distributions are the distributions satisfying 
\be
h(s)=s+(1-s)\log(1-s)L(\log \tfrac1{1-s}),
\ee
where $L$ is slowly varying at infinity.

\subsection{Other cases}
In the ``light-tailed'' case (i.e.\ $\EE W<\infty$) and in the ``explosive'' case (when~\eqref{eq:no-expl} does not hold), we get the following, much simpler results:

\begin{proposition}[Explosive case]\label{prop:easy-discr1}
If \eqref{eq:no-expl} fails, then
there exist almost surely finite random variables $M$ and $i_\ast\leq M$ 
such that the total number of tables $M_n\to M$ almost surely and
the convergence \eqref{eq:one-table}
holds almost surely as $n\uparrow\infty$.
\end{proposition}

\begin{proposition}[Light-tailed case]\label{prop:easy-discr2}
If $\mathbb EW<\infty$, then there exists a sequence of i.i.d.\ random variables $(\Phi_i)_{i\geq 1}$ such that
\[\frac1n(X_1(n), X_2(n), \ldots) \to (\Phi_1, \Phi_2(1-\Phi_1), \Phi_3(1-\Phi_2)(1-\Phi_1), \ldots),\]
almost surely as $n\uparrow\infty$.
If, in addition, $\mathbb E[W\log W]<\infty$, then $\mathbb P(\Phi_1 >0) = 1$.
\end{proposition}
This result is consistent with the result in the classical CRP process (corresponding to $W=1$ almost surely), for which it is known that the joint distribution of the random variables $(\Phi_i)_{i\geq 1}$ is Beta$(1, \theta)$. In this particular case, the distribution of $(\Phi_1, \Phi_2(1-\Phi_1), \Phi_3(1-\Phi_2)(1-\Phi_1), \ldots)$ is called GEM$(1, \theta)$.

\subsection{Embedding into continuous time}
All our proofs rely on embedding the process in continuous time.
We define our continuous time process as follows: 
at time 0, there are no customers in the restaurant,
at any time, each customer in the restaurant carries a clockwatch that
rings at rate~$1$, and the restaurant's clock rings at rate
$\theta$. Whenever a clock rings, a new group of customers enters the
restaurant and, if the clock that rang was the restaurant's clock,
they all sit at a new, unoccupied table, while if the clock was a customer's
clock, then they all sit at the same table as this customer. 
Because of the choice of Poissonian clocks, 
if we let $s_n$ denote the time when the $n$-th group of customers enter the restaurant and $Z_i(t)$ be the size of the $i$-th table at time $t$, for all $i\geq 1$ and $t\geq 0$, then
\begin{equation}\label{eq:coupling}
(Z_1(s_n), Z_2(s_n), \ldots)_{n\geq 0} = (X_1(n), X_2(n),\ldots)_{n\geq 0}.
\end{equation}
This equality is true in distribution, 
but the two processes can be coupled in a way that this holds almost surely.

For all $n\geq 1$, we let $\tau_n$ be the time at which the $n$-th table is first occupied.
By definition, the process $(\tau_n)_{n\geq 1}$ is a Poisson process of parameter~$\theta$.
Also, for all $i\geq 0$, $Z_i(t)$ 
is a continuous time branching process of offspring distribution~$1+\mu$ 
(with a slight abuse of notation, we let $1+\mu$ denote the distribution of $1+W$; there is a shift by one because the particle/customer that reproduces does not die) and with branching rate equal to one.
In other words, for all $i\geq 1$,
\[Z_i(t) = Y_i(t-\tau_i)_+,\]
where $(Y_i)_{i\geq 1}$ is a sequence of i.i.d.\ continuous time
branching processes of offspring distribution $1+\mu$, branching
rate~$1$, and initial value $Y_i(0) = \hat W_i$, and where $\hat W_i$ is
the size of the group that opens table~$i$. Note that, by definition,
$(\hat W_i)_{i\geq 1}$ is a sequence of i.i.d.\ copies of $W_1$. 

The following lemma is crucial in our proofs and explains the importance and name of Assumption~\eqref{eq:no-expl}:
\begin{lemma}[{see, e.g., Athreya and Ney~\cite[Theorem~III.2.1]{AN}}]\label{lem:expl}
Let $(Y(t))_{t\geq 0}$ be the branching process of reproduction rate~1 and offspring distribution~$1+\mu$. 
If~\eqref{eq:no-expl} holds then, almost surely, $Y(t)<\infty$ for all $t\geq 0$.
If~\eqref{eq:no-expl} fails then, with positive probability, there exists an almost surely finite random variable $\zeta$ such that $Y(\zeta)=\infty$.
\end{lemma}

This implies the following:
\begin{lemma}\label{lem:inf_tables}
If~\eqref{eq:no-expl} holds then $s_n\uparrow\infty$ almost surely as $n\uparrow\infty$.
\end{lemma}

In particular, if $\EE W<\oo$ then $s_n\uparrow\oo$ almost surely.

\begin{proof}[Proof of Lemma \ref{lem:inf_tables}]
Assume that $s:=\lim_{n\uparrow\infty} s_n<\infty$ with positive probability. 
Since, almost surely, $(\tau_n)_{n\geq1}$ only has finitely many points before time~$s$, almost surely, the number of tables created by time $s$ is
finite.  Letting $n\to\oo$, one of these tables would have to have infinite
occupancy by time $s$, contradicting Lemma \ref{lem:expl}.
\end{proof}

The following are the continuous-time versions of 
Theorem \ref{thm:one-table-discr}
and
Propositions \ref{prop:easy-discr1} and~\ref{prop:easy-discr2}.
We let $M(t)$ be the number of occupied (opened) tables at time~$t$ and $N(t) = \sum_{i=1}^{M(t)}Z_i(t)$ be the number of customers in the restaurant at time~$t$.

\begin{theorem}\label{thm:one-table}
If the group-size distribution satisfies~\eqref{eq:inf-mean} and~\eqref{eq:no-expl}, then $s_n\to\infty$ almost surely as $n\uparrow\infty$ (we recall that $s_n$ is the time at which the $n$-th group enters the restaurant). Furthermore, there is an almost surely finite index $i_\ast$ such that
$\max_{i\geq 1}Z_i(t)=Z_{i_\ast}(t)$ for all $t$ large enough, and
\be
\frac{Z_{i_\ast}(t)}{\sum_{j=1}^{M(t)} Z_j(t)}\to 1
\ee
in probability as $t\to\oo$.
If, in addition, \eqref{eq:one-table} holds then the convergence is
almost sure. 
\end{theorem}

\begin{proposition}\label{prop:cont1}
If \eqref{eq:no-expl} does not hold, then
there exist two almost surely finite random variables $\xi>0$ and $i_\ast>0$ such that, almost surely,
$Z_{i_\ast}(\xi) = \infty$ and, for all $i\neq i_\ast$, $Z_i(\xi)<\infty$.
\end{proposition}

\begin{proposition}\label{prop:cont2}
If $\EE W<\infty$
then there exists a sequence of i.i.d.\ random variables
$(\Phi_i)_{i\geq 1}$ such that 
\[
\frac1{N(t)}(Z_1(t), Z_2(t), \ldots) \to 
(\Phi_1, \Phi_2(1-\Phi_1), \Phi_3(1-\Phi_2)(1-\Phi_1), \ldots),
\]
almost surely as $n\uparrow\infty$.
If, in addition, $\mathbb E[W\log W]<\infty$, then $\mathbb P(\Phi_1 >0) = 1$.
\end{proposition}

Theorem~\ref{thm:one-table-discr} and
Proposition~\ref{prop:easy-discr2} follow directly
from~\eqref{eq:coupling} and Lemma  \ref{lem:inf_tables},
together with Theorem~\ref{thm:one-table} and 
Proposition~\ref{prop:cont2}, respectively.
The argument for Proposition \ref{prop:easy-discr1} is slightly more involved:

\begin{proof}[Proof of Proposition \ref{prop:easy-discr1}]
By Proposition~\ref{prop:cont1}, there exists $\xi<\infty$ and
$i_\ast$ such that $Z_{i_\ast}(\xi) = \infty$ and
$Z_i(\xi)<\infty$ for all $i\neq i_\ast$. 
If we let $G(t)$ be the number of groups that have entered the
restaurant at time $t$, this implies that $G(\xi)= \infty$ (because
all the groups have finite size, almost surely).  Thus,
$s_n\uparrow\xi$ almost surely as $n\uparrow\infty$. 
Thus, for all $i\neq i_\ast$, because $t\mapsto Z_i(t)$ is almost
surely non-decreasing, $Z_i(s_n)\leq Z_i(\xi)$, for all $n\geq 0$.  
Thus,
\[\sum_{i\neq i_\ast} Z_i(s_n) \leq \sum_{i\neq i_\ast} Z_i(\xi)<\infty,\]
because $M(\xi)$, the number of tables opened before time $\xi$ is
almost surely finite (by definition $(M(t))_{t\geq 0}$ is a Poisson
process of parameter~$\theta$). 
Therefore, almost surely as $n\uparrow\infty$,
\[\lim_{n\uparrow\infty} \frac{X_{i_\ast}(n)}{\sum_{i\geq 1} X_i(t)}
=\lim_{n\uparrow\infty} \frac{Z_{i_\ast}(s_n)}{\sum_{i\geq 1}Z_i(s_n)}
= \lim_{n\uparrow\infty}\frac{1}{1+\sum_{i\geq 1}Z_i(s_n)/Z_{i_\ast}(s_n)} = 1,\]
as claimed.
Also, if we let $M(t)$ be the number of tables opened before time~$t$,
for all $t\geq 0$, then $M_n = M(s_n)$ for all $n\geq 0$, and thus
$\lim_{n\uparrow\infty} M_n = M(\xi)<\infty$, which concludes the
proof. 
\end{proof}

We prove Theorem~\ref{thm:one-table} in Section~\ref{sec:main},
and Propositions~\ref{prop:cont1} and~\ref{prop:cont2} in Section~\ref{sec:other}.

\subsection*{AI statement}

The technical lemmas in Section~\ref{ss:AI}
(that is, Lemmas \ref{lem:PhiV-tail},
\ref{lem:rap_var} and \ref{lem:finally})
were all proved by Chat GPT.  Other than that, AI tools 
were not used.

\section{Proof of Theorem \ref{thm:one-table}}\label{sec:main}

In this section we prove Theorem \ref{thm:one-table}. 
The proof relies on the following result of Grey, 
which gives an estimate for the size of a branching process at large time, under the assumption that the offspring distribution has infinite mean but satisfies the non-explosion condition~\eqref{eq:no-expl}:

\begin{theorem}[Grey~{\cite[Theorem~3]{Grey77}}]\label{th:grey}
Let $(V(t))_{t\geq 0}$ be a continuous-time branching process in which each individual reproduces after an exponential time of parameter~1
and with an offspring distribution~$\mu$, 
independently of all other individuals. 
We assume that $V(0)=1$ and that $\mu$ has infinite mean and that its probability generating function $h$ satisfies~\eqref{eq:no-expl}.
We also assume that $\mu(\{0\}) = 0$ (in particular the process does not go extinct) and $\mu(\{1\}) <1$ . 
Fix $y_0\in (0, 1)$, and let
\begin{equation}\label{eq:def_Phi}
\Phi(y) = \exp\bigg(\int_{y_0}^y \frac{\mathrm dx}{h(1-x)-(1-x)}\bigg),
\end{equation}
for all $y\in (0, 1)$.
Then, $\Phi$ is a continuous function that decreases strictly from $\infty$ to
0 and is slowly varying at~$y=0$.  We have, almost surely as
$t\uparrow\infty$, 
\[\mathrm e^{-t}\Phi(V(t)^{-1}) \to \Phi(S),\]
where $S$ is a uniform random variable on $(0, 1)$.
\end{theorem}

In other words, under the assumptions of Theorem~\ref{th:grey}, almost surely as $t\uparrow\infty$,
\[V(t) = \frac1{\Phi^{-1}((\Phi(S)+o(1))\mathrm e^t)}\]
As pointed out by Grey, if 
$h(s)=s+(1-s)\log (1-s)$, for all $s\geq 0$ (as  in~\eqref{eq:h-special}), 
then $\Phi(s)=\log\nicefrac1s$, for all $s\in(0,1)$.

The first step in proving Theorem~\ref{thm:one-table} 
is to apply Grey's result to each of the tables in the restaurant. 
This is not quite immediate because Grey's result holds under the assumption that $V(0) = 1$, 
while the tables in the restaurant may be opened by a group of more than one customer.

Before going into the proof, we provide here a useful formula that relates $\Phi$ with $s\in (0,1)\mapsto F_t(s)=\EE[s^{V(t)}]$. This formula is stated in \cite[eq. (7)]{Grey77}, although slightly differently. 

\begin{lemma}\label{lem:backward-Phi}
Let $\Phi$ be Grey's function in Theorem \ref{th:grey}.
For all $s\in(0,1)$ and $t\geq 0$, we let $F_t(s)=\EE[s^{V(t)}]$ be the moment-generating function of the population size at time $t$. 
For all $s\in(0,1)$ and $t\geq 0$,
\be\label{eq:backward-Phi}
\e{t}\Phi(1-F_t(s))=\Phi(1-s).
\ee
\end{lemma}
\begin{proof}
For $s\in(0,1)$ fixed let $u(t)=1-F_t(s)$.
The Kolmogorov backward equation is
\be
\frac{\partial F_t(s)}{\partial t}=h(F_t(s))-F_t(s)
=h(1-u(t))-(1-u(t)).
\ee
The definition of $\Phi$ gives
\be
\Phi'(y)=\frac{\Phi(y)}{h(1-y)-(1-y)}.
\ee
Thus
\be
\frac{\partial}{\partial t} \Phi(u(t))=
-\frac{\partial F_t(s)}{\partial t} \Phi'(u(t))=
-\Phi(u(t)).
\ee
Combined with the initial data $\Phi(u(0))=\Phi(1-s)$ this gives 
$\Phi(u(t))=\Phi(1-s)\e{-t}$ which is equivalent to \eqref{eq:backward-Phi}.
\end{proof}

\subsection{Technical lemmas provided by AI}
\label{ss:AI}

In this subsection we collect three technical lemmas on the branching process $(V(t))_{t\geq 0}$ and the function $\Phi$, both defined in Theorem~\ref{th:grey}.
The statements and proofs of these three lemmas were supplied to us by ChatGPT.
The first two lemmas give asymptotic estimates for $\Phi^{-1}$ at
infinity; the third one gives a tail bound for $V(t)$. 

Firstly, Theorem~\ref{th:grey} implies that $\Phi$ is slowly varying
at $0$; we show that this implies that $\Phi^{-1}$ varies rapidly at
infinity, with an estimate on the speed of decay:

\begin{lemma}\label{lem:rap_var}
Recall that $g(x) =(1-h(1-x))/x$, for all $x\in (0,1]$. 
The inverse function $\Phi^{-1}:(0,\oo)\to (0,\oo)$ is strictly
decreasing to 0 and satisfies,
for all $a>1$ and all $y>0$ such that $g(y)>1$, 
\be\label{eq:rap_var_explicit}
\frac{\Phi^{-1}(ay)}{\Phi^{-1}(y)}\leq
\exp(-(\log a) (g(\Phi^{-1}(y))-1)).
\ee
In particular $\Phi^{-1}$
is rapidly varying at $\oo$ in the sense that 
\be\label{eq:rap_var}
\lim_{r\uparrow\infty}\frac{\Phi^{-1}(b r)}{\Phi^{-1}(a r)} = 0,
\qquad \text{for } b>a>0.
\ee
Therefore $\Phi^{-1}$ satisfies the following Potter bound:
For all $p>0$ and $A>1$, there exists $x_0$ such that, 
for all $y\geq x\geq x_0$,
\be\label{eq:rap_var_Potter}
\frac{\Phi^{-1}(y)}{\Phi^{-1}(x)}
\leq A\left(\frac{y}{x}\right)^{-p}.
\ee
\end{lemma}
\begin{proof}
The fact that $\Phi^{-1}$ is strictly decreasing to~0 follows directly from the facts that 
$\Phi$ is strictly decreasing and $\lim_{x\downarrow0} \Phi(x) =\infty$.
We start by proving~\eqref{eq:rap_var_explicit}. First note that, by
definition of $\Phi$ (see~\eqref{eq:def_Phi}), for all $x>0$, 
\be
\Phi(x)  = \mathrm{cst}\cdot
\exp\Big(\int_x^{x_0}\frac{\dd u}{u (g(u)-1)}\Big),
\ee
where $\mathrm{cst} = \exp(\int_{y_0}^{x_0} {\dd u}/{u (g(u)-1)})$.
We now take $y>0$ and set $x=\Phi^{-1}(y)$ and $z=\Phi^{-1}(ay)$. 
Since $\Phi^{-1}$ is decreasing and $a>1$, we have $z<x$.
Furthermore, since $g$ is non-increasing by definition,
\be
\log a =
\log\frac{\Phi(z)}{\Phi(x)}
=
\int_z^x\frac{\dd u}{u (g(u)-1)}
\leq
\frac1{g(x)-1}\int_z^x\frac{\dd u}{u}
=
\frac{\log(x/z)}{g(x)-1},
\ee
which concludes the proof of~\eqref{eq:rap_var_explicit}.
Equation~\eqref{eq:rap_var} follows immediately since
$g(x)\to h'(1-)=\oo$ as $x\to0$.
The Potter bound \eqref{eq:rap_var_Potter} is a standard
consequence of rapid variation and monotonicity,
which can be deduced e.g.\ from
\cite[Prop. 2.2.3 and 2.4.4(iv)]{BGT}.  
We provide here a short argument:
We fix $A>1$ and $p>0$, and let $b\in(1,A^{1/p})$.
By~\eqref{eq:rap_var_explicit}, 
for all sufficiently large $u$,
\be
\frac{\Phi^{-1}(bu)}{\Phi^{-1}(u)}\le b^{-p}.
\ee
We now choose \(n\ge0\) such that $b^n x\le y<b^{n+1}x$.
Using the fact that $\Phi^{-1}$ is decreasing, we get that, for all sufficiently large $x$,
\be
\frac{\Phi^{-1}(y)}{\Phi^{-1}(x)}
\le \frac{\Phi^{-1}(b^n x)}{\Phi^{-1}(x)}
\le b^{-pn}
\le b^p\left(\frac yx\right)^{-p}
\le A\left(\frac yx\right)^{-p},
\ee
where we have used the fact that  \(y/x<b^{n+1}\).
\end{proof} 

Second, we provide an asymptotic estimate that will be useful when applying 
Lemma~\ref{lem:rap_var} in the proof of Theorem \ref{thm:one-table}: 
\begin{lemma}\label{lem:finally}
Assume that \eqref{eq:g-big} holds.  Then
for any constant $C>0$,
\be
g(\Phi^{-1}(C\e{t}))-\log t\to\oo\qquad
\text{as } t\to \oo.
\ee
\end{lemma}
\begin{proof}
For all $x>0$, we let
\be
H(x)=\int_x^{y_0} \frac{\dd u}{u(g(u)-1)}.
\ee
We first prove that
\be\label{eq:truc2}
g(x)-\log H(x)\to\oo\qquad\text{as }x\to 0.
\ee
Indeed, by \eqref{eq:g-big}, for all $u>0$ small enough,
$g(u)-1\geq \log\log(\frac1u)$.  Thus
\[
H(x)\leq \frac1{\log\log(\frac1{y_0})}\int_x^{y_0}
\frac{\dd u}{u}\leq
C \log \tfrac{y_0}{x}.
\]
Thus, by \eqref{eq:g-big},
\[
g(x)-\log H(x)\geq g(x)- \log (C \log \tfrac{y_0}{x})\to\oo,
\]
as claimed in~\eqref{eq:truc2}.
By definition, $\log \Phi(x)=H(x)$ for all $x>0$ and thus
$H(\Phi^{-1}(C\e t)))=\log (C\e t)= t + O(1)$ as $t\uparrow\infty$.
We thus get
\be
g(\Phi^{-1}(C\e{t}))-\log t=
g(\Phi^{-1}(C\e{t}))-\log H(\Phi^{-1}(C\e t))+o(1)
\to \oo,
\ee
by \eqref{eq:truc2} and because 
$\Phi^{-1}(C\e t)\to 0$ as $t\to \oo$.
\end{proof}

Finally, we provide a tail-bound on $V(t)$: 
\begin{lemma}\label{lem:PhiV-tail}
Let $V(t)_{t\geq0}$ be the branching process defined in Theorem \ref{th:grey}.
For all $x>0$ and $t>0$,
\be\label{eq:PhiV-tail}
\PP(\Phi(V(t)^{-1})\geq x)\leq  \frac{\Phi^{-1}(\e{-t}x)}{1-1/\mathrm e}.
\ee
\end{lemma}

\begin{proof}
First note that, for all $s\in(0,1)$
and $v\geq 1$,
\[1-s^{V(t)}\geq (1-s^v)\one\{V(t)\geq v\}.\]
We now let $F_t(x)=\EE[x^{V(t)}]$ for all $x>0$, 
and take $s=1-1/v$ to get
\[\PP(V(t)\geq v)\leq \frac{1-F_t(1-1/v)}{1-(1-\frac1v)^v}
\leq \frac{1-F_t(1-1/v)}{1-1/\mathrm e}.\]
Letting $v=1/\Phi^{-1}(x)$, writing 
$\hat F_t(s)=1-F_t(1-s)$, and using the fact that $\Phi$ is decreasing, we get 
\be
\PP\big(\Phi(V(t)^{-1})\geq x\big)=
\PP\Big(V(t)\geq \frac{1}{\Phi^{-1}(x)}\Big)\leq 
\frac{\hat F_t(\Phi^{-1}(x))}{1-1/\mathrm e}.
\ee
By the Kolmogorov backward equation 
\eqref{eq:backward-Phi}  we have
$\hat F_t(y)=\Phi^{-1}(\e{-t}\Phi(y))$, and plugging this in gives
\eqref{eq:PhiV-tail}. 
\end{proof}

\subsection{Size of a fixed table}
Grey's result (Theorem \ref{th:grey}) applied to our setting gives:
\begin{proposition}\label{prop:tab_size_conv}
For all $i\geq 1$, almost surely as $t\uparrow\infty$,
\begin{equation}\label{eq:cv_hatV_and_Z}
\mathrm e^{-t}\Phi(\hat V_i(t)^{-1}) \to K_i,
\quad\text{ and }\quad
\mathrm e^{-(t-\tau_i)}\Phi(Z_i(t)^{-1}) \to K_i,
\end{equation}
where $(K_i)_{i\geq 1}$ is a sequence of i.i.d.\ random variables satisfying $\mathbb P(K_1>0) = 1$. 
\end{proposition}

\begin{proof}
We apply Theorem \ref{th:grey} to the $i$-th table: 
let $\hat W_i$ be the size of the group that opens this table.
By definition, for all $t\geq \tau_i$,
\begin{equation}\label{eq:Z_intermsof_hatV}
Z_i(t) = \hat V_i(t-\tau_i),
\end{equation}
where $(\hat V_i)_{i\geq 1}$ is a sequence of i.i.d.\ copies of a
continuous-time branching process $\hat V$ of branching rate~$1$, offspring
distribution $1+W$, and initial value~$\hat V(0) = \hat W_1$. 
We can thus write, for all $i\geq 1$,
\begin{equation}\label{eq:def_hatV}
\hat V_i(t) = \sum_{k=1}^{\hat W_i} V^{\sss (i)}_k(t-\tau_i),
\end{equation}
where $(V^{\sss (i)}_k)_{i\geq 1, k\geq 1}$ 
are i.i.d.\ copies of a continuous-time branching process of branching
rate~$1$, offspring distribution $1+W$, and initial value~$V(0) =1$.
By Theorem~\ref{th:grey}, almost surely as $t\uparrow\infty$, 
for all $k, i\geq 1$,
\be\label{eq:hatV_terms_lim}
\mathrm e^{-t}\Phi(V^{\sss (i)}_k(t)^{-1}) \to \Phi(S_k^{\sss (i)}),
\ee
where $(S_k^{\sss (i)})_{k, i\geq 1}$ is a sequence of i.i.d.\ random
variables, uniformly-distributed on $(0,1)$. 
We let $S^{\sss (i)}_{(1)}> S^{\sss (i)}_{(2)}> \ldots > S^{\sss
  (i)}_{(\hat W_i)}$ be the order statistics of $S^{\sss (i)}_1,
\ldots, S^{\sss (i)}_{\hat W_i}$.  Because $\Phi$ is decreasing, we get that
\[\Phi(S^{\sss (i)}_{(1)})<\Phi(S^{\sss (i)}_{(2)})<\ldots
<\Phi(S^{\sss (i)}_{(\hat W_i)}).\]
We now let $K$ be the index such that $S^{\sss (i)}_K=S^{\sss (i)}_{(\hat W_i)}$.
For all $1\leq k\leq \hat W_i$ such that $k\neq K$,
\[\frac{V^{\sss (i)}_k(t-\tau_i)}{V^{\sss (i)}_K(t-\tau_i)}
\to 0.\]
Indeed, we first choose $\varepsilon$ small enough so that $(1+\varepsilon)\Phi(S_k^{\sss (i)})<(1-\varepsilon)\Phi(S_K^{\sss (i)})$. Then, for all $t$ large enough, by~\eqref{eq:hatV_terms_lim}, almost surely for all $t$ large enough, 
\[\Phi(V^{\sss (i)}_k(t-\tau_i)^{-1}) \leq (1+\varepsilon) \Phi(S_k^{\sss (i)})\mathrm e^{t-\tau_i},\]
and
\[\Phi(V^{\sss (i)}_K(t-\tau_i)^{-1}) \geq (1-\varepsilon) \Phi(S_K^{\sss (i)})\mathrm e^{t-\tau_i}.\]
Thus, because $\Phi^{-1}$ is decreasing, we get
\[\frac{V^{\sss (i)}_k(t-\tau_i)}{V^{\sss (i)}_K(t-\tau_i)}
\leq \frac{\Phi^{-1}((1-\varepsilon) \Phi(S_K^{\sss (i)})\mathrm e^{t-\tau_i})}{\Phi^{-1}((1+\varepsilon) \Phi(S_k^{\sss (i)})\mathrm e^{t-\tau_i})}\to 0,\]
as $t\uparrow\infty$,
by~\eqref{eq:rap_var}. 
Thus, by~\eqref{eq:def_hatV},
\[\frac{\hat V_i(t)}{V^{\sss (i)}_K(t-\tau_i)}\to 1,
\]
almost surely as $t\uparrow\infty$. In particular, for all $t$ large enough;
\[\frac{V^{\sss (i)}_K(t-\tau_i)}{1+\varepsilon}\leq \hat V_i(t)\leq \frac{V^{\sss (i)}_K(t-\tau_i)}{1-\varepsilon},\]
which implies
\[\frac{\Phi((1+\varepsilon)/V^{\sss (i)}_K(t-\tau_i))}{\Phi(1/V^{\sss (i)}_K(t-\tau_i))}\leq 
\frac{\Phi(1/\hat V_i(t))}{\Phi(1/V^{\sss (i)}_K(t-\tau_i))}\leq \frac{\Phi((1-\varepsilon)/V^{\sss (i)}_K(t-\tau_i))}{\Phi(1/V^{\sss (i)}_K(t-\tau_i))}.\]
By slow variation of $\Phi$ at $0$, this implies
\[\frac{\Phi(1/\hat V_i(t))}{\Phi(1/V^{\sss (i)}_K(t-\tau_i))}\to 1,\]
almost surely as $t\uparrow\infty$, and thus
\[\mathrm e^{-(t-\tau_i)}\Phi(1/\hat V_i(t)) \to \Phi(S_K^{\sss (i)}),\]
which concludes the proof: set $K_i = \mathrm e^{-\tau_i}\Phi(S_K^{\sss (i)})$.
\end{proof}

\subsection{Index of the largest tables}

For all $1\leq i\leq M(t)$, we let $n_i(t)$ be the index of the $i$-th
largest table at time~$t$. 
The main result in this subsection is the following:
\begin{proposition}\label{prop:indices}
For any $k\geq 1$
the stochastic process $(n_1(t),n_2(t),\dotsc,n_k(t))_{t\geq 0}$ 
is eventually tight. I.e.\ for all $\eta>0$, there exist $N>0$ and $T>0$ such that, for all $t\geq T$,
\[\mathbb P(n_1(t),n_2(t),\dotsc,n_k(t)> N)\leq \eta.\]
\end{proposition}

To prove this 
we first prove that young tables cannot be large:

\begin{lemma}\label{lem:young_tables}
There exists $C>0$ such that, for all $\eps>0$,  
there exists $T_0 = T_0(\varepsilon)$ large enough such that,
for all $T\geq T_0$, for all $t\geq 0$,
\be\label{eq:young_tables}
\mathbb P\big(\max_{1\leq i\leq M(t)} \mathrm e^{-t}\Phi(Z_i(t)^{-1})
{\bf 1}_{\tau_i\geq T}\geq \varepsilon\big)\leq 
\tfrac C\eps \e{-T}.
\ee
\end{lemma}

\begin{proof}
We fix $\varepsilon>0$ and $T>0$. 
First note that, for $t<T$, if $\tau_i\geq T$, then $Z_i(t) = 0$ and thus $\Phi(Z_i(t)^{-1}) = 0$, implying that~\eqref{eq:young_tables} holds (its left-hand side is 0 in this case).
For all $t\geq T$,
\ba
&\mathbb P(\max_{1\leq i\leq M(t)} \mathrm e^{-t}\Phi(Z_i(t)^{-1}){\bf 1}_{\tau_i\geq T}\geq \varepsilon)
\leq \mathbb E\bigg[\sum_{i=1}^{M(t)}
\mathbb P\big(\mathrm e^{-t}\Phi(Z_i(t)^{-1})\geq \varepsilon\mid(\tau_i)_{i\geq 1}\big){\bf 1}_{\tau_i\geq T}\bigg]\\
&= \int_T^{t} \theta \mathrm ds \,
\mathbb P\big(\Phi(V(t-s)^{-1})\geq \varepsilon\mathrm e^{t}\big)
=  \int_0^{t-T} \theta \mathrm du \,
\mathbb P\big(\Phi(V(u)^{-1})\geq \varepsilon\mathrm e^{t-u}\big)\\
&\leq \frac{\theta}{1-\e{-1}} 
\int_0^{t-T}  \mathrm du \, \Phi^{-1}(\eps \e{t-u})
= \frac{\theta}{1-\e{-1}} 
\int_T^{t}  \mathrm du \, \Phi^{-1}(\eps \e{u}),
\ea
by Lemma~\ref{lem:PhiV-tail}.
We now apply the Potter bound \eqref{eq:rap_var_Potter}
with $p=A=1$: there exists $x_0$ such that, for all $x\geq x_0$,
\[\Phi^{-1}(x)\leq \frac{x_0 \Phi^{-1}(x_0)}{x}.\] 
We choose $T_0= T_0(\eps)$ large enough so that $\varepsilon \mathrm e^{T_0}\geq x_0$.
With this choice, $\Phi^{-1}(\eps \e{u})\leq  x_0\Phi^{-1}(x_0) \e{-u} /\eps$ for all $u\geq T_0$, and thus, for all $t\geq T\geq T_0$,
\be\mathbb P(\max_{1\leq i\leq M(t)} \mathrm e^{-t}\Phi(Z_i(t)^{-1}){\bf 1}_{\tau_i\geq T}\geq \varepsilon)
\leq
\frac C\eps \e{-T},
\ee
where $C = x_0\Phi^{-1}(x_0)$ (note that $C$ does not depend on $\eps$ nor $T$), 
which concludes the proof.
\end{proof}

\begin{proof}[Proof of Proposition \ref{prop:indices}]
We first prove that
the stochastic process
$(\tau_{n_1(t)},\tau_{n_2(t)},\dotsc,\tau_{n_k(t)})_{t\geq 0}$
is eventually tight, for any fixed $k\geq 1$.
First note that, for all $T>0$, for all $\varepsilon>0$, for all $t\geq 0$,
\ban
&\mathbb P(\max(\tau_{n_1(t)}, \ldots, \tau_{n_k(t)})>T)\notag\\
&\leq \mathbb P(\max(\tau_{n_1(t)}, \ldots, \tau_{n_k(t)})>T 
\text{ and }\max_{1\leq i\leq M(t)}\mathrm e^{-t}\Phi(Z_i(t)^{-1})
{\bf 1}_{\tau_i\geq T}<\varepsilon)\notag\\
&+ \mathbb P(\max_{1\leq i\leq M(t)}\mathrm e^{-t}\Phi(Z_i(t)^{-1})
{\bf 1}_{\tau_i\geq T}\geq \varepsilon).\label{eq:mach0}
\ean
If $\max(\tau_{n_1(t)}, \ldots, \tau_{n_k(t)})>T$, let $\ell = \ell(t) \in \{1, \ldots, k\}$ denote the smallest integer such that $\tau_{n_\ell(t)}>T$, 
then $\min(Z_1(t), \ldots, Z_\ell(t))\leq Z_{n_{\ell}(t)}$ (otherwise, the $n_{\ell}(t)$-th family is not the $\ell$-th largest at time $t$, which is a contradiction).
This implies that $\min(Z_1(t), \ldots, Z_k(t))\leq Z_{n_{\ell}(t)}$, and thus
\[\max_{1\leq i\leq M(t)}\mathrm e^{-t}\Phi(Z_i(t)^{-1}){\bf 1}_{\tau_i>T}
= \mathrm e^{-t}\Phi(Z_{n_\ell(t)}(t)^{-1})
\geq \min\big(\mathrm e^{-t}\Phi(Z_1(t)^{-1}), \ldots, \mathrm e^{-t}\Phi(Z_k(t)^{-1})\big),\] 
because $\Phi$ is decreasing.
We thus get
\ba
&\mathbb P(\max(\tau_{n_1(t)}, \ldots, \tau_{n_k(t)})>T 
\text{ and }\max_{1\leq i\leq M(t)}\mathrm e^{-t}\Phi(Z_i(t)^{-1})
{\bf 1}_{\tau_i\geq T}<\varepsilon)\\
&\quad\quad\quad\leq \mathbb P(\min\big(\mathrm e^{-t}\Phi(Z_1(t)^{-1}), \ldots, \mathrm e^{-t}\Phi(Z_k(t)^{-1})<\varepsilon)
\to \mathbb P(\min(K_1, \ldots, K_k)<\varepsilon),\ea
as $t\uparrow\infty$
by Proposition \ref{prop:tab_size_conv} and by dominated convergence.
Recall that, almost surely $K_i>0$ for all $i\geq 1$; thus, there exists $\varepsilon>0$ sufficiently small such that
 $ \mathbb P(\min(K_1, \ldots, K_k)<\varepsilon)\leq \eta/4$.
For this choice of $\varepsilon$, there exists $T_1 = T_1(\varepsilon, \eta)$ such that, for all $t\geq T_1$,
\be\label{eq:mach1}
\mathbb P(\max(\tau_{n_1(t)}, \ldots, \tau_{n_k(t)})>T 
\text{ and }\max_{1\leq i\leq M(t)}\mathrm e^{-t}\Phi(Z_i(t)^{-1})
{\bf 1}_{\tau_i\geq T}<\varepsilon)\leq \eta/2.\ee
By Lemma \ref{lem:young_tables}, there exists $T_2 = T_2(\varepsilon, \eta)$ such that, for all $T\geq T_2$, for all $t\geq 0$,
\begin{equation*}
\mathbb P(\max_{1\leq i\leq M(t)}\mathrm e^{-t}\Phi(Z_i(t)^{-1})
{\bf 1}_{\tau_i\geq T}\geq \varepsilon)\leq \eta/2.
\end{equation*}
Together with~\eqref{eq:mach0} and~\eqref{eq:mach1}, this gives that, for all $\eta>0$, for all $T\geq T_2$, for all $t\geq T_1$,
\[\mathbb P(\max(\tau_{n_1(t)}, \ldots, \tau_{n_k(t)})>T)\leq \eta,\]
as desired.
%
Now note that, for all $N>0$, $T>T_2$, and $t\geq T_1$,
\begin{align*}
&\PP(\max(n_1(t),n_2(t),\dotsc,n_k(t))>N)
\leq \PP(\max(\tau_{n_1(t)},\tau_{n_2(t)},\dotsc,\tau_{n_k(t)})>T)\\
&\hspace{3cm}+\PP(\max(n_1(t),n_2(t),\dotsc,n_k(t))>N,
\max(\tau_{n_1(t)},\tau_{n_2(t)},\dotsc,\tau_{n_k(t)})\leq T)\\
&\leq \eta/2+ \PP(\mathrm{Poi}(\theta T)>N)
\leq \eta/2+ \frac{\theta T}{N},
\end{align*}
where we used that $(\tau_i)_{i\geq 1}$ is a Poisson process of
intensity $\theta$. 
Thus, there exists $N$ large enough so that
\[\PP(\max(n_1(t),n_2(t),\dotsc,n_k(t))>N)\leq \eta,\]
which concludes the proof.
\end{proof}

\subsection{Exponent analysis}

To investigate the table-sizes, we proceed along the lines of
\cite{BMMU}.  We define the \emph{exponents}
\be
\Theta_i(t):=K_i \,\e{t-\tau_i},
\ee
where $K_i$ are independent copies of $K$
as in Proposition \ref{prop:tab_size_conv}, 
and the $\tau_i$ are the creation-times of
the tables which follows a Poisson process of intensity 1 (we set
$\theta=1$).  
In light of Proposition \ref{prop:tab_size_conv},   we have that, for all $i\geq 1$,
\begin{equation}\label{eq:asympt_size}
Z_i(t)=\Phi^{-1}((K_i+o(1))\e{t-\tau_i})^{-1}=
\Phi^{-1}((1+o(1))\Theta_i(t))^{-1},
\end{equation}
almost surely as $t\uparrow\infty$.
In the special case \eqref{eq:h-special} 
we have $\Phi(s)=\log\nicefrac1s$ and thus
$Z_i(t)\approx\exp(\Theta_i(t))$, which is why we call the
$\Theta_i(t)$ `exponents'.
The basic idea is that the largest table is likely to be the table
with largest exponent, hence we first focus on the exponents.

\begin{lemma}\label{lem:K_tails}
For any $p>0$ there is $r_0$ such that 
\be
\PP(K>r)\leq r^{-p},\qquad r\geq r_0.
\ee
\end{lemma}
\begin{proof}
Since $\Phi$ is monotone decreasing we have
\be
\PP(K>r)=\PP(S_{(W)}<\Phi^{-1}(r))=
1-\EE[\PP(S>\Phi^{-1}(r))^W]=
1-h(1-\Phi^{-1}(r)).
\ee
Now notice that, for any $\delta>0$, the non-explosion condition
implies that
$1-h(1-x)\leq x(\log \frac1x)^{1+\delta}\leq \sqrt x$
for all small enough $x>0$.
Indeed, the non-explosion condition is that
for all $\eps>0$
\be
-\oo=\int_{1-\eps}^1 \frac{\dd s}{h(s)-s}=
\int_0^\eps \frac{\dd x}{x-(1-h(1-x))},
\ee
while if $1-h(1-x)> x(\log \frac1x)^{1+\delta}$
for some $\delta>0$ then for small enough $\eps>0$
\be
\Big|\int_0^\eps \frac{\dd x}{x-(1-h(1-x))}
\Big|\leq
2 \int_0^\eps \frac{\dd x}{x(\log\frac1x)^{1+\delta}}
<\oo.
\ee
It follows that, $\PP(K>r) \leq \sqrt{\Phi^{-1}(r)}$ 
for all large enough $r$.
Since $\Phi^{-1}$ is rapidly varying, the result now follows from the
Potter bound \eqref{eq:rap_var_Potter}.
\end{proof}

Note that the  pairs $\Pi=\{(\tau_i,K_i):i\geq1\}$ 
form a Poisson process
on $[0,\oo)\times[0,\oo)$ with intensity measure 
$\dd \pi=\dd s\times\dd \phi$,
where $\phi$ is the distribution of $K$.  We set
\be
A_t(x)=\{(s,w)\in[0,\oo)^2:s\leq t, w\e{t-s}>x\},
\ee
the set of pairs corresponding to exponents that are $>x$.
We define the order statistics
\be
\Theta^{(1)}(t)>\Theta^{(2)}(t)> \Theta^{(3)}(t)>\dotsc
\ee
of the exponents.
Let $m_1(t),m_2(t),m_3(t),\dotsc$ denote the indices of the
\emph{exponents}
ordered by decreasing size at time $t$, that is
$\Theta^{(j)}(t)=\Theta_{m_j(t)}(t)$.
In particular $\Theta_{m_1}(t)$ is the largest exponent at time $t$.
Also let $n_1(t),n_2(t),n_3(t),\dotsc$ denote the indices of the
\emph{families}
ordered by decreasing size at time $t$, that is
$Z^{(j)}(t)=Z_{n_j(t)}(t)$.
In particular $Z_{n_1}(t)$ is the largest family at time $t$.

The following
bounds the probability that there is ever created an exponent which is
comparable to the size of the current size of the exponent which was
largest at time $t$:

\begin{proposition}\label{prop:new-exp}
For all $t\geq 0$, we let
\be
B_t=\{\exists\;\tau_j>t:\Theta_j(\tau_j)>\Theta_{m_1(t)}(\tau_j)\}
\ee
There exists a constant $C>0$ such that 
for any bounded, measurable function $f$,
for all $t$ large enough,
\be
\EE[\one_{B_t} f(\Theta^{(1)}(t))]
\leq C\EE\Big[\frac{f(\Theta^{(1)}(t))}{\Theta^{(1)}(t)}\Big].
\ee
\end{proposition}
\begin{proof}
Let $\phi$ be the distribution of $K$.
We use Mecke's formula to condition on the creation time 
$\tau_{m_1(t)}=s$ and the weight $K_{m_1(t)}=w$ of the largest
exponent at time $t$, i.e.\ $\Theta^{\sss (1)}(t)=w\e{t-s}$:
\be\begin{split}
&\EE[\one_{B_t} f(\Theta^{(1)}(t)]\\
&\quad=\int_0^t\dd s\int_0^\oo \dd \phi(w)\;
\PP(w\e{t-s}>\max_{\tau_i\leq t} \Theta_i(t))
\PP(\exists\;\tau_j>t:K_j>w\e{\tau_j-s})
f(w\e{t-s}).
\end{split}\ee
Here
\be\begin{split}
\PP(\exists\;\tau_j>t:K_j> w\e{\tau_j-s})
&\leq \EE[\#\{j:\tau_j>t, K_j> w\e{\tau_j-s}\}]\\
&=\pi(\{(p,q)\in[0,\oo)^2:p>t,q>w\e{p-s}\})\\
&=\int_t^\oo\dd p \; \phi(w\e{p-s},\oo).
\end{split}\ee
By Lemma \ref{lem:K_tails} we have that $\phi(r,\oo)\leq r^{-1}$ 
for large enough $r$, which means that for some constant $C>0$ we have
$\phi(r,\oo)\leq C r^{-1}$ for all $r>0$. 
Thus 
\be\begin{split}
\PP(\exists\;\tau_j>t:K_j>w\e{\tau_j-s})
&\leq \int_t^\oo\dd p \; \frac C{w\e{p-s}}
=\frac C{w\e{t-s}}.
\end{split}\ee
By Mecke's formula in reverse,
\be
\int_0^t\dd s\int_0^\oo \dd \phi(w)
\PP(w\e{t-s}>\max_{\tau_i\leq t} \Theta_i(t))
\frac{f(w\e{t-s})}{w\e{t-s}}=
C\EE\Big[\frac{f(\Theta^{(1)}(t))}{\Theta^{(1)}(t)}\Big].\qedhere
\ee
\end{proof}

\begin{lemma}\label{lem:theta1}
Let $0<x_t<\e{t}$.  Then for some $c>0$ we have
\be
\PP(\Theta^{(1)}(t)\leq x_t)
\leq \e{-c(t-\log x_t)}.
\ee
\end{lemma}

\begin{proof}
We have $\PP(\Theta^{(1)}(t)\leq x_t)
=\PP(\Pi(A_t(x_t))=\es)=\exp(-\pi(A_t(x_t)))$, where
\be\label{eq:piA}\begin{split}
\pi(A_t(x_t))&=\int_0^t\dd s\;\phi(x_t\e{s-t},\oo)
\geq \int_0^{t-\log x_t}\dd s\;\phi(x_t\e{s-t},\oo)\\
&\geq \int_0^{t-\log x_t}\dd s\;\phi(1,\oo)
=c (t-\log x_t)
\end{split}
\ee
with $c=\phi(1,\oo)$.  The bound follows.
\end{proof}

Notice that if $\tau_i\leq s$ and $t\geq s$ then
\be\label{eq:exp-growth}
\Theta_i(t)=K_i\e{t-\tau_i}
=\e{t-s}K_i\e{s-\tau_i}=\e{t-s}\Theta_i(s).
\ee
In particular, if $\tau_i,\tau_j\leq s$ and
$\Theta_i(s)>\Theta_j(s)$
then for all $t\geq s$ we have
\be
\Theta_i(t)=\e{t-s}\Theta_i(s)>\e{t-s}\Theta_j(s)=\Theta_j(t).
\ee
That is, exponents existing before a given time $s$ never change their
relative order.  Thus, the only way for an exponent to be overtaken is
if a new exponent is created which is immediately larger.
That is, for $i<j$ we have that  $\Theta_i$ is overtaken by
$\Theta_j$ if and only if
\be
K_j=\Theta_j(\tau_j)>\Theta_i(\tau_j)=K_i\e{\tau_j-\tau_i}.
\ee
Combining this with the above lemmas allow to prove the one-table
theorem:

\begin{proof}[Proof of Theorem \ref{thm:one-table}]
Let $B_t$ denote the event in Proposition \ref{prop:new-exp}, 
and let $x_t<\e{t}$.  Then
\be\begin{split}
\PP(B_t)&\leq \PP(\Theta^{(1)}(t)\leq x_t)+
\PP(B_t\cap\{\Theta^{(1)}(t)\geq x_t\})\\
&\leq \e{-c(t-\log x_t)}+
C \EE\Big[\frac{\one\{\Theta^{(1)}(t)\geq x_t\}}
{\Theta^{(1)}(t)}\Big]
\leq \e{-c(t-\log x_t)}+\frac C{x_t}.
\end{split}\ee
We now let $t_k=k$ and $x_t=\e{t/2}$; 
with this choice, 
$\sum_{k\geq 1} \PP(B_{t_k})<\oo$. 
Thus, by the first Borel--Cantelli lemma, there exists an
almost surely finite $m^\ast_1$ and an almost surely finite~$t_0$
such that 
$m_1(t)=m_1^\ast$ for all $t\geq t_0$. 
Let $t\geq t_0$ and consider 
\be\label{eq:obvious}
\frac{Z^{(1)}(t)}{Z_{m_1^*}(t)}\geq 1.
\ee
Recall that $n_1(t)$ 
denotes the index of the largest family at time~$t$,
i.e.\ $Z^{(1)}(t) = Z_{n_1(t)}(t)$,
and more generally $n_i(t)$ 
denotes the index of the $i$-th largest family at time~$t$.

Let $(t'_m)_{m\geq 0}$ be a sequence of times going to $+\oo$.
By Proposition \ref{prop:indices}, 
there exists a subsequence $(t'_{m_k})_{k\geq 0}$ along which 
$(n_1(t'_{m_k}),n_2(t'_{m_k}))$ converges to some almost surely finite random variable $(n_1^\ast, n_2^\ast)$.
In fact, for all $t$ large enough along this subsequence, $(n_1(t),n_2(t))= (n_1^\ast,n_2^\ast)$.  We claim that, necessarily, $n_1^\ast=m_1^\ast$.  
Indeed, assume  that $n_1^\ast \neq m_1^\ast$.  
Then, by~\eqref{eq:exp-growth} and by definition of $m_1^\ast$, almost surely,
\be\label{eq:a_doesntdepend_t}
\frac{\Theta_{n_1^\ast}(t)}{\Theta_{m_1^\ast}(t)}=
\frac{K_{n_1^\ast}}{K_{m_1^\ast}}
\e{\tau_{m_1^\ast}-\tau_{n_1^\ast}}<1.
\ee
Thus, almost surely, there exists $\delta>0$ small enough such that
\be\label{eq:def_a}
a:=\frac {1-\delta}{1+\delta}
\frac {\Theta_{m_1^\ast}(t)}{\Theta_{n_1^\ast}(t)}
>1.
\ee
Note that, by~\eqref{eq:a_doesntdepend_t}, $a$ is a random variable that does not depend on $t$.
Then, by Grey's theorem, there exists $t(\delta)$ such that, for all $t\geq t(\delta)$,
\be\label{eq:step3}
\frac{Z_{n_1^\ast}(t)}{Z_{m_1^\ast}(t)}
\leq
\frac
{\Phi^{-1}( (1-\delta)\Theta_{m_1^\ast}(t))}
{\Phi^{-1}((1+\delta)\Theta_{n_1^\ast}(t))}
=
\frac
{\Phi^{-1}(a (1+\delta)\Theta_{n_1^\ast}(t))}
{\Phi^{-1}((1+\delta)\Theta_{n_1^\ast}(t))}
\to 0,
\ee 
almost surely as $t\uparrow\infty$,
where the convergence holds due to
the rapid variation of $\Phi^{-1}$ (see Lemma~\ref{lem:rap_var}).
This contradicts \eqref{eq:obvious},
and thus concludes the proof that $n_1^\ast=m_1^\ast$.

Thus, for all $t$ large enough along the subsequence $(t'_{m_k})_{k\geq 0}$, $n_1(t) = n_1^\ast = m_1^\ast$, implying that
\begin{equation}\label{eq:truc}
\frac{\sum_{j=2}^{M(t)}Z^{(j)}(t)}{Z^{(1)}(t)}
=\frac{\sum_{j=2}^{M(t)}Z_{n_j(t)}(t)}{Z_{m_1^\ast}(t)}
\leq
M(t)\frac{Z_{n_2(t)}(t)} {Z_{m_1^\ast}(t)}.
\end{equation}
To conclude the proof, it is enough that the right hand side of \eqref{eq:truc}
converges to 0 almost surely.
For all $t$ large enough along the subsequence $(t'_{m_k})_{k\geq 0}$, $n_2(t)=n_2^\ast\neq n_1^\ast=m_1^\ast$.
Similarly to~\eqref{eq:a_doesntdepend_t}, \eqref{eq:def_a}, and~\eqref{eq:step3}, we get that, there exists $\delta>0$ small enough and $t'(\delta)$ large enough such that, for all $t\geq t'(\delta)$,
\be
\frac{Z_{n_2^\ast}(t)}{Z_{m_1^\ast}(t)}
\leq
\frac
{\Phi^{-1}(a' (1+\delta)\Theta_{n_2^\ast}(t))}
{\Phi^{-1}((1+\delta)\Theta_{n_2^\ast}(t))}
\ee 
where
\be
a'=\frac {1-\delta}{1+\delta}
\frac {\Theta_{m_1^\ast}(t)}{\Theta_{n_2^\ast}(t)}
>1.
\ee
Also, $a'$ is a random variable that does not depend on~$t$.
Using Lemma \ref{lem:rap_var}, we get
\be\begin{split}
M(t)\frac{Z_{n_2^\ast}(t)}{Z_{m_1^\ast}(t)}
&\leq M(t)\exp\big(-(\log a')
[g(\Phi^{-1}((1+\delta)\Theta_{n_2^\ast}(t)))-1]
\big)\\
&=M(t)\exp\big(-(\log a')
[g(\Phi^{-1}(C\e{t}))-1]
\big)
\end{split}\ee
for some (random) constant $C>0$.
By~\eqref{eq:truc}, using Lemma \ref{lem:finally} and the fact that 
$M(t)\leq 2\theta t$ almost surely for all $t$ large enough,
we get that, almost surely at $t$ goes to infinity along the subsequence $(t'_{m_k})_{k\geq 0}$,
\be\label{eq:conclusion_proof}
\frac{\sum_{j=2}^{M(t)}Z^{(j)}(t)}{Z^{(1)}(t)}\to 0.
\ee
We have thus showed that, for any sequence $(t'_m)_{m\geq 0}$
diverging to $+\infty$, there exists a subsequence
$(t_{m_k})_{k\geq  0}$ such that~\eqref{eq:conclusion_proof} holds
  and $n_1(t)\to m_1^\ast$
as $t$ tends to
infinity along the subsequence $(t_{m_k})_{k\geq 0}$ .
This implies that~\eqref{eq:conclusion_proof} holds
and $n_1(t)\to m_1^\ast$
as $t\uparrow\infty$, which concludes the proof
(with $i^\ast=m_1^\ast$).
\end{proof}

\section{The explosive and light-tailed cases}\label{sec:other}

\subsection{Proof of Proposition \ref{prop:cont1} (explosive case)}

We assume that \eqref{eq:no-expl} fails.
For all $i\geq 1$, consider the explosion time of the $i$-th branching
process: 
\[
\zeta_i = \inf\{t\geq 0 \colon Y_i(t) = \infty\}\leq \oo.
\]
These are i.i.d.\ random variables and,
by Lemma \ref{lem:expl},
$\alpha:=\PP(\zeta_i<\infty)$ is strictly positive.
Thus, almost surely, $\inf_{i\geq 1} \zeta_i<\infty$.
Next let 
\[
\xi_i =\tau_i + \zeta_i = \inf\{t\geq 0\colon Z_i(t) = \infty\}
\] 
be the time at which the $i$-th table ``explodes'',
so $\PP(\xi_i<\oo)=\PP(\zeta_i<\oo)=\alpha$.
By right-continuity, if $\xi_i<\oo$ then  $Z_i(\xi_i)=\oo$.
Recall that  the random variables~$\tau_i$ are absolutely
continuous and independent of the i.i.d.\ random variables
$(\zeta_i)_{i\geq 1}$.  It follows that
the set $\{\xi_i:\xi_i<\oo\}\se[0,\oo)$ of finite explosion times has
no accumulation points in $[0,\oo)$, thus 
\[
\xi := \min \{\xi_i: i\geq 1\}
\]
is well-defined.  Moreover, $\xi=\xi_{i_\ast}$ for a unique (random)
index $i_\ast$.
Then $Z_{i_\ast}(\xi)=Z_{i_\ast}(\xi_{i_\ast})=\oo$
and $Z_{i}(\xi)<\oo$ for $i\neq i_\ast$, as required.  \hfill\qed


\subsection{Proof of Proposition \ref{prop:cont2} (light-tail case)}

When $\mathfrak m = \mathbb E[W]<\oo$ then
there are almost surely finite random variables $\Psi_i$ such that 
for all $i\geq 1$, almost surely as $t\uparrow\infty$,
\[
\mathrm e^{-(1+\frak m)t}Y_i(t) \to \Psi_i.
\]
We used that $Y_i$ is a branching process with offspring distribution
$1+\mu$. 
In particular, for the first table,
\[\mathrm e^{-(\frak m+1)(t-\tau_1)} Z_i(t) \to \Psi_1,\]
almost surely as $t\uparrow\infty$.
Recall that $N(t)$ denotes the total number of customers in the
restaurant, and note that $(N(t))_{t\geq \tau_1}$ is a branching
process of offspring distribution $\mu+1$, with immigrants arriving at
Poisson rate $\theta>0$. 
By~\cite[Proposition~2.4]{AGS08}, 
\[\lim_{t\uparrow\infty} \mathrm e^{-(\frak m+1)(t-\tau_1)}N(t) =
  \Psi',
\]
where $\Psi'$ has an absolutely continuous distribution on $(0,\infty)$.
We thus get that, almost surely as $t\uparrow\infty$,
\begin{equation}\label{eq:limit_first_table}
\frac{Z_1(t)}{N(t)} \to \frac{\Psi_1}{\Psi'}=:\Phi_1.
\end{equation}
Now note that the process $(Z_2(t), Z_3(t), \ldots)_{t\geq \tau_1}$ 
(i.e.\ the restaurant without its first table)
is a copy of $(Z_1(t), Z_2(t), \ldots)_{t\geq 0}$, independent of $Z_1(t)$.
Thus,~\eqref{eq:limit_first_table} applied to this new restaurant gives
\[\frac{Z_2(t)}{N(t)-Z_1(t)} \to \Phi_2,\]
where $\Phi_2$ is an independent copy of $\Phi_1$.
This gives
\[\frac{Z_2(t)}{N(t)} = 
\frac{Z_2(t)}{N(t)-Z_1(t)}\cdot\frac{N(t)-Z_1(t)}{N(t)}
\to \Phi_2(1-\Phi_1).\]
By induction on $i\geq 1$, we thus get that, for all $i\geq 1$,
\[\frac{Z_i(t)}{N(t)} \to \Phi_i\prod_{j=1}^{i-1}(1-\Phi_j),\]
almost surely as $t\uparrow\infty$, where $(\Phi_i)_{i\geq 1}$ is a sequence of i.i.d.\ random variables.

In the case when $\mathbb E[W\log W] <\infty$, 
we have that $\mathbb P(\Psi_i = 0)$ is equal to the probability of
extinction of $Y_i$, which is equal to zero since $W\geq1$ almost
surely.  Thus $\Phi_i>0$ almost surely in this case.
\hfill\qed

\subsection*{Acknowledgement}

We thank D. Ahlberg and M. Deijfen for discussion at the start of this project.

\bibliography{Kina}
\bibliographystyle{plain}

\end{document}